\documentclass[12pt]{amsart}
\usepackage{graphicx}
\usepackage{amsfonts,amssymb,amscd}
\usepackage{eucal}
\usepackage{xcolor}
\usepackage{amsfonts,amssymb,amscd}
\newcommand{\R}{\mathbb{R}}

\newtheorem{theorem}{Theorem}[section]
\newtheorem{lemma}[theorem]{Lemma}
\theoremstyle{definition}
\newtheorem{definition}[theorem]{Definition}
\newtheorem{definitionlemma}[theorem]{Definition--Lemma}

\theoremstyle{remark}
\newtheorem{remark}[theorem]{Remark}
\numberwithin{equation}{section}
\usepackage{graphicx}
\usepackage{hyperref}
\usepackage{geometry}
\usepackage{comment}
\usepackage[all]{xy}
\DeclareMathOperator{\Len}{Len}
\DeclareMathOperator{\im}{im}

\begin{document}

\title{Gordian Diagrams and Energy on the Reidemeister Graph}
\date{\today}
\author{Jos\'e Ayala Hoffmann}
\address{Universidad de Tarapac\'a, Casilla 7D, Iquique, Chile}
\email{jayalhoff@gmail.com}
\author{Friedrich Bauermeister}
\address{Department of Mathematics, Dartmouth College}
\email{friedrich.bauermeister.gr@dartmouth.edu}

\baselineskip=20 true pt
\baselineskip=1.1\normalbaselineskip

\begin{abstract} \baselineskip=20 true pt
 \baselineskip=1.1\normalbaselineskip

A Gordian unknot, if it exists, is a topologically trivial embedded closed curve in three-space that cannot be continuously deformed into a round circle without exceeding its initial length and while maintaining a prescribed positive thickness throughout. The existence of a Gordian unknot is an open problem. We study a two-dimensional analog in which non-overlapping unit disks placed in the complementary regions impose geometric constraints on diagrams. The energy of a knot diagram is defined as the infimum of the lengths of its disk diagram realizations within the same combinatorial type.

We discuss two different forms of Gordian behavior. The first is continuous and geometric; we construct a Gordian pair of disk diagram minimizing length in their combinatorial type which cannot be joined by a path along which length does not exceed their common minimum. The second is discrete and combinatorial; in the Reidemeister graph, whose vertices are knot diagrams and whose edges correspond to single Reidemeister moves, we show that the Goeritz unknot diagram is a strict local minimizer of our knot diagram energy, hence it cannot be unknotted with any sequence of Reidemeister moves without increasing its length above its initial length.
\end{abstract}

\maketitle

\section{Introduction}

Classical knot theory treats knots as infinitely thin curves so that strands may pass arbitrarily close to one another during an isotopy. Physical knots, such as ropes and filaments, have positive thickness and finite length and their material cannot be stretched. A \emph{Gordian unknot} is a thick unknot that cannot be deformed into a round circle while keeping its thickness and without exceeding its initial length. More generally, two topologically equivalent configurations form a \emph{Gordian pair} if neither can be deformed into the other under these constraints. The question of geometrically obstructed unknotting arose in the early development of knot energies by O'Hara \cite{OHara1991} and Freedman, He, and Wang \cite{FreedmanHeWang1994}. In particular, the latter asked whether the M\"obius energy admits critical unknots other than round circles. Gordian unknots were investigated numerically by Piera\'nski, Przybyl, and Stasiak \cite{PieranskiPrzybylStasiak2000}. Gordian links and unlinks were constructed by Coward and Hass \cite{CowardHass2015}, Kusner and Kusner \cite{KusnerKusner2023}, Bauermeister \cite{Bauermeister2026}, and Ayala Hoffmann and Hass \cite{AyalaHoffmannHass2026}. The existence of a Gordian unknot remains open.

\begin{figure}[htbp]
\centering
\includegraphics[width=.9\textwidth]{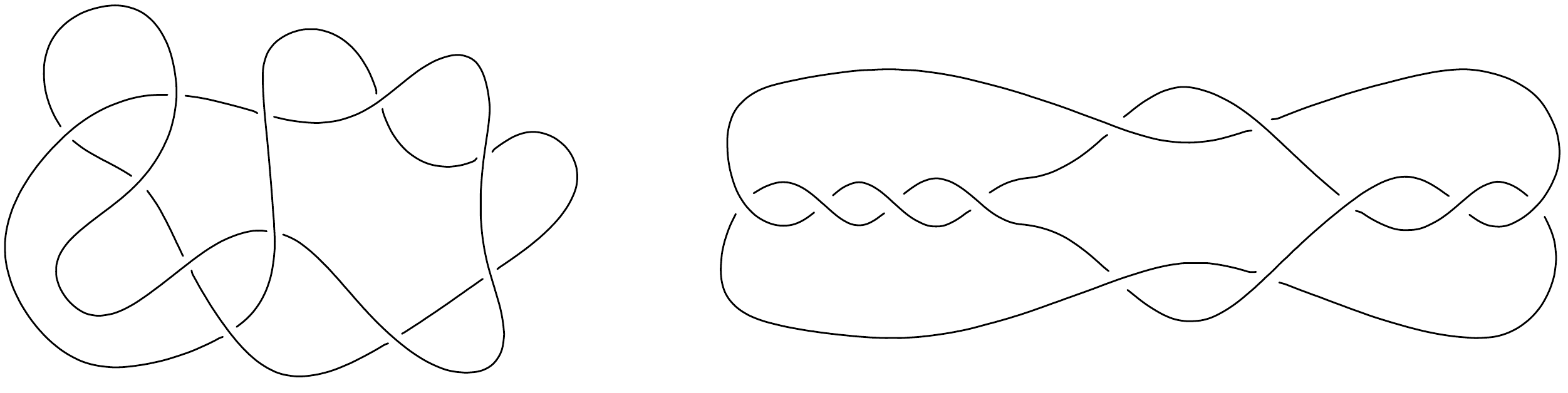}
\caption{The two unknot diagrams under consideration. The left diagram shows a choice of over/under crossing data for the geometric Gordian pair constructed in Section~\ref{subsec:pair-obstruction}. The right diagram is the Goeritz unknot diagram~\cite{Goeritz1934}, which we show is a strict local minimizer of disk diagram energy on the Reidemeister graph.}
\label{fig:unknots_intro}
\end{figure}

We study the planar analog using the disk diagrams of Ayala Hoffmann, Kirszenblat, and Rubinstein \cite{AyalaHoffmannKirszenblatRubinstein2025}, in which the existence of unit disks in the complementary regions encodes self-separation. Our two instances of Gordian behavior are based on the knot diagrams shown in Figure~\ref{fig:unknots_intro}.

In Section~\ref{subsec:pair-obstruction} we construct two disk diagrams that are global length minimizers in their common path component but cannot be joined by a path along which length does not exceed their common minimum (Theorem~\ref{thm:geometric-gordian-pair}). The obstruction is a cluster of five unit disks whose cyclic order must remain constant along any such path.

In Section~\ref{sec:discrete-energy} we introduce an energy on the Reidemeister graph, whose vertices are knot diagrams and whose edges correspond to single Reidemeister moves. We assign to each vertex its \emph{disk diagram energy}, the infimal length of disk diagrams ambiently isotopic in $\R^2$ to a representative of its shadow (the diagram with the over/under crossing data forgotten). By establishing an explicit upper bound for the energy of the Goeritz unknot diagram \cite{Goeritz1934} and computer-assisted linear programming lower bounds for the energies of its neighbors in the Reidemeister graph, we show that every Reidemeister move from this diagram strictly increases its energy. Hence the Goeritz diagram is a Gordian unknot diagram. Our approach connects the geometric viewpoint of knot energies \cite{OHara1991,FreedmanHeWang1994} with the study of hard unknot diagrams \cite{Goeritz1934,FreedmanHeWang1994,BurtonChangLoefflerMariaDeMesmaySchleimerSedgwickSpreer2024} by establishing a geometrically defined energy barrier on the Reidemeister graph.

\section{A Gordian pair of disk diagrams}
\label{subsec:pair-obstruction}

Let $\gamma:S^1\to\R^2$ be a $C^1$ immersion whose self-intersections consist of finitely many isolated points and intervals, each of finite multiplicity.

Suppose two local branches of $\gamma$ meet at an isolated point or along a common interval. We can take a closed topological disk containing this point or interval in its interior such that each branch meets the boundary in two points and all four points are distinct. We say that the two branches cross if their boundary points alternate around the boundary of the disk. Otherwise we call their contact non-crossing.

The connected components of $\R^2\setminus\im(\gamma)$ are called the complementary regions of $\gamma$. Exactly one is unbounded. For each complementary region $U$, we choose a point $p_U\in U$. At each point or interval of self-intersection where no two branches cross, we take a small topological disk about the contact avoiding the points $p_U$. Since no two pairs of ends alternate on its boundary, we can join the ends of each branch by disjoint arcs inside the disk. Any two such choices are isotopic with the boundary fixed. Two complementary regions $U$ and $V$ are called equivalent if $p_U$ and $p_V$ lie in the same complementary region after this perturbation. We call the union of the regions in each equivalence class a merged complementary region.

\begin{definition}\label{def:discpace}
We call $\gamma$ a \emph{disk diagram} if:
\begin{itemize}
\item Every crossing self-intersection has multiplicity two.

\item For every $s\in S^1$, there exist an open interval $I\subset S^1$ containing $s$ and two open unit disks $B_+$ and $B_-$ whose boundaries are tangent to $\gamma$ at $\gamma(s)$, whose centers lie on opposite sides of the tangent line, and such that
$$\gamma(I)\cap(B_+\cup B_-)=\emptyset.$$

\item Every bounded merged complementary region contains an open unit disk.
\end{itemize}

We denote the space of disk diagrams, equipped with the $C^1$ topology, by $\mathcal{D}$.
\end{definition}

An almost identical definition was given by the first author, Kirszenblat, and Rubinstein in \cite[Definition~2.14]{AyalaHoffmannKirszenblatRubinstein2025} as a generalization of ribbon diagrams. For a single immersed loop, our definition differs from theirs only in allowing non-crossing self-intersection points and intervals to have arbitrary finite multiplicity.

\begin{definition}[Reachability and Gordian pairs of disk diagrams]\label{def:gordian-disc-pair}
Let $D_1,D_2\in\mathcal{D}$. We say that $D_2$ is \emph{reachable} from $D_1$ if there is a continuous path $\eta:[0,1]\to\mathcal{D}$ from $D_1$ to $D_2$ such that $\Len(\eta(t))\leq\Len(D_1)$ for all $t\in[0,1]$.

We call $D_1$ and $D_2$ \emph{topologically equivalent} if they lie in the same path component of $\mathcal{D}$. We call $(D_1,D_2)$ a \emph{Gordian pair of disk diagrams} if they are topologically equivalent and neither is reachable from the other.
\end{definition}

\begin{figure}[h]
\centering
\includegraphics[width=1\textwidth]{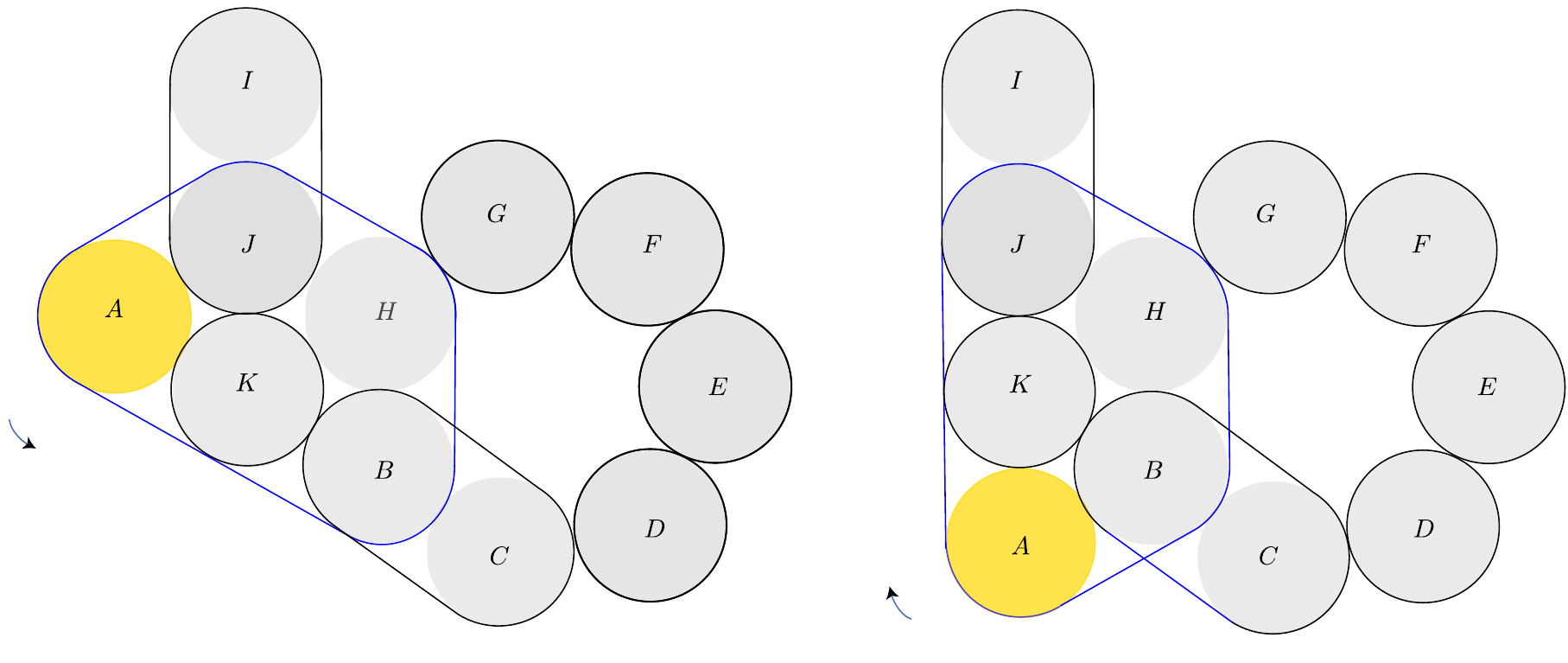}
\caption{The disk diagrams $D_1$ (left) and $D_2$ (right). In each diagram the blue segment encloses the disks $A,B,H,J,K$, with $A$ shown in yellow.}
\label{fig:2dgordian}
\end{figure}

The two disk diagrams $D_1$ and $D_2$ in Figure~\ref{fig:2dgordian} correspond to the unknot diagram shown on the left in Figure~\ref{fig:unknots_intro}. They differ in the position of the disk $A$ and the geometry of the blue loop. In $D_1$, the disk $A$ is tangent to $J$ and $K$. In $D_2$, it is tangent to $K$ and $B$.

\begin{theorem}\label{thm:geometric-gordian-pair}
The diagrams $D_1$ and $D_2$ in Figure~\ref{fig:2dgordian} form a Gordian pair of disk diagrams.
\end{theorem}

\begin{proof}
Note that each diagram has eleven bounded complementary regions and can be decomposed into eight loops. Five loops enclose the disks $D$, $E$, $F$, $G$, and $K$, respectively. Two stadium curves enclose the pairs $I,J$ and $B,C$, and the blue trapezoid-shaped loop simultaneously encloses the disks $A,K,B,H,J$. Each stadium consists of two unit semicircles and two straight segments of length $2$. The blue loop has straight segments of lengths $4,2,2,2$ and circular arcs of total length $2\pi$. Thus
$$\Len(D_1)=\Len(D_2)=5(2\pi)+2(2\pi+4)+(2\pi+10)=16\pi+18.$$

As suggested in Figure~\ref{fig:2dgordian}, the disk $A$ can be rolled around $K$ from tangency with $J$ to tangency with $B$, continuously deforming the blue loop while keeping the other seven loops fixed. This gives a path in $\mathcal{D}$ joining $D_1$ and $D_2$.

Along any path in $\mathcal{D}$ starting at $D_1$, the eight loops continue to enclose their respective merged complementary regions. Each of the five loops enclosing a single unit disk has length at least $2\pi$, and each of the two loops enclosing a pair of unit disks has length at least $2\pi+4$, as in \cite[Sections~6.1 and~6.3]{AyalaHoffmannKirszenblatRubinstein2025}. The blue loop encloses five unit disks and therefore by \cite[Theorem~6.1]{AyalaHoffmannHenryVilaxa2026} has length at least $2\pi+10$. Adding these bounds gives a lower bound of $L=16\pi+18$. Each loop attains its minimum possible length in both $D_1$ and $D_2$, hence both diagrams are global length minimizers in their common path component of $\mathcal{D}$.

Suppose there exists a path from $D_1$ to $D_2$ along which the length never exceeds $L$. Every diagram on this path would have length $L$, so every summand would attain its lower bound of $2\pi$, $2\pi+4$, or $2\pi+10$ respectively. In particular, the blue loop would enclose the five disks $A,K,B,H,J$ with length exactly $2\pi+10$ throughout the path.

At a length of $2\pi+10$, if the blue loop bounds the closed unit neighborhood of the convex hull $P$ of the five centers, $P$ is uniquely determined. By \cite[Theorem~6.1]{AyalaHoffmannHenryVilaxa2026}, all five centers lie on $\partial P$. Since $\partial P$ has length $10$ and the centers are at least $2$ apart, they occur at intervals of length $2$ along $\partial P$, starting at any vertex. The five centers are thus uniquely determined. They vary continuously in their respective regions. In particular, their cyclic order is constant. In $D_1$ the clockwise order starting at $J$ is $J,H,B,K,A$, whereas in $D_2$ it is $J,H,B,A,K$. Thus, there is no path joining $D_1$ and $D_2$ in $\mathcal{D}$ along which the length remains at most $L$. Since $D_1$ and $D_2$ have the same length, neither is reachable from the other.
\end{proof}

\section{Gordian unknots in the Reidemeister graph}\label{sec:discrete-energy}

\begin{figure}[h]
\centering
\includegraphics[width=1\textwidth]{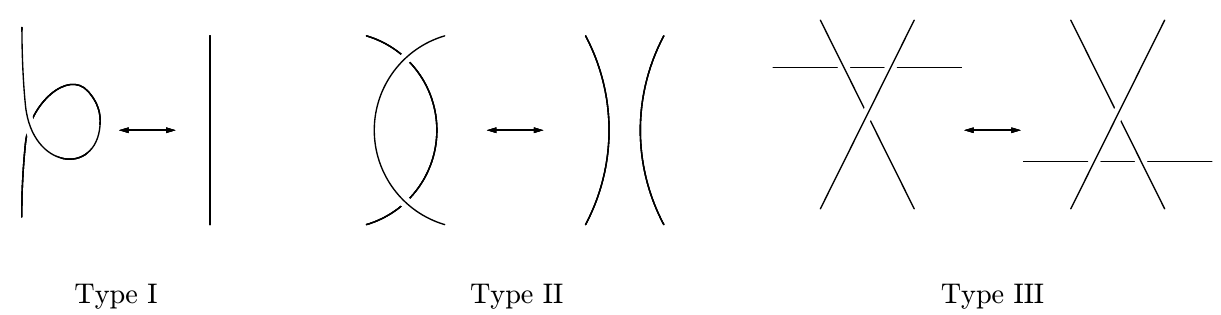}
\caption{The three Reidemeister moves. A type I move changes the number of crossings by one, a type II move by two, and a type III move preserves the number of crossings.}
\label{fig:reidemeister}
\end{figure}

We next consider knot diagrams and the Reidemeister moves between them, illustrated in Figure~\ref{fig:reidemeister}. Let $\gamma:S^1\to\R^2$ be an immersion whose only self-intersections are finitely many transverse double points, with over/under data at each crossing. We consider two such immersions equivalent if, up to reparametrization, an ambient isotopy of $\R^2$ takes one to the other preserving the over/under data. We call the equivalence class $[\gamma]$ a \emph{knot diagram}. Its \emph{shadow} is the class obtained by forgetting the over/under data.

\begin{definition}[disk diagram energy]\label{def:disc-energy}
Let $[\gamma]$ be a knot diagram. Let $\mathcal{D}_{[\gamma]}$ be the set of disk diagrams ambiently isotopic in $\R^2$ to a representative of its shadow. We define the \emph{disk diagram energy} of $[\gamma]$ by
$$\mathcal{E}([\gamma])=\inf_{D\in\mathcal{D}_{[\gamma]}}\Len(D).$$
\end{definition}

We consider the Reidemeister graph, see Barbensi and Celoria~\cite{BarbensiCeloria2020}.

\begin{definition}[Reidemeister graph]
The vertices of the \emph{Reidemeister graph} are knot diagrams. Two vertices are joined by an edge if they have representatives that differ by a single Reidemeister move.
\end{definition}

Two knot diagrams represent the same knot if and only if they lie in the same connected component of the Reidemeister graph. We assign to each vertex $[\gamma]$ its disk diagram energy $\mathcal{E}([\gamma])$.

\begin{definition}[Reachability in the Reidemeister graph]
Let $[\gamma_1]$ and $[\gamma_2]$ be knot diagrams. We say that $[\gamma_2]$ is \emph{reachable} from $[\gamma_1]$ if there is a path in the Reidemeister graph from $[\gamma_1]$ to $[\gamma_2]$ such that $\mathcal{E}([\gamma])\leq\mathcal{E}([\gamma_1])$ for all vertices $[\gamma]$ on the path.
\end{definition}

\begin{definition}[Strict local minimizer]
We call a knot diagram $[\gamma]$ a \emph{strict local minimizer} of disk diagram energy if $\mathcal{E}([\gamma])<\mathcal{E}([\gamma'])$ for all vertices $[\gamma']$ adjacent to $[\gamma]$ in the Reidemeister graph.
\end{definition}

\begin{definition}[Gordian pairs of knot diagrams]
Let $[\gamma_1]$ and $[\gamma_2]$ be knot diagrams. We call $([\gamma_1],[\gamma_2])$ a \emph{Gordian pair of knot diagrams} if they represent the same knot and neither is reachable from the other in the Reidemeister graph.

Let $[0]$ denote the trivial diagram of the unknot. We call an unknot diagram $[\gamma]$ a \emph{Gordian unknot diagram} if $([0],[\gamma])$ is a Gordian pair of knot diagrams.
\end{definition}

\begin{remark}
Any two distinct strict local minimizers representing the same knot form a Gordian pair. Every disk diagram admissible in the definition of disk diagram energy encloses at least one unit disk and therefore has length at least $2\pi$. The unit circle attains this bound, so $\mathcal{E}([0])=2\pi$ is the global minimum of disk diagram energy.

Let $[\gamma]\ne[0]$ be an unknot diagram that is a strict local minimizer. Every diagram $[\gamma']$ adjacent to $[\gamma]$ satisfies
$$\mathcal{E}([\gamma'])>\mathcal{E}([\gamma]).$$
Thus, neither the first move along a path from $[\gamma]$ to $[0]$ nor the last move along a path from $[0]$ to $[\gamma]$ can satisfy the respective energy constraint. Hence $([0],[\gamma])$ is a Gordian pair and $[\gamma]$ is a Gordian unknot diagram.
\end{remark}

\begin{definitionlemma}\label{lem:disc-cycle-length}
For each integer $k\geq1$, we define
$$b(1)=0,\qquad b(2)=4,\qquad b(3)=6,\qquad b(4)=8,\qquad b(k)=10\text{ for }k\geq5.$$
If a rectifiable simple closed curve $C\subset\R^2$ encloses $k$ pairwise disjoint open unit disks, then $\Len(C)\geq 2\pi+b(k)$.
\end{definitionlemma}

The length of an enclosing curve is at least the perimeter of the convex hull of the enclosed disks. The minimum perimeter values for up to five disks were stated in \cite[Section~3]{CantarellaKusnerSullivan2002} and proved for up to five disks in \cite{AyalaHoffmannHenryVilaxa2026}. For $k>5$, the bound follows by considering any five of the enclosed disks.

\begin{figure}[htbp]
\centering
\includegraphics[width=\textwidth]{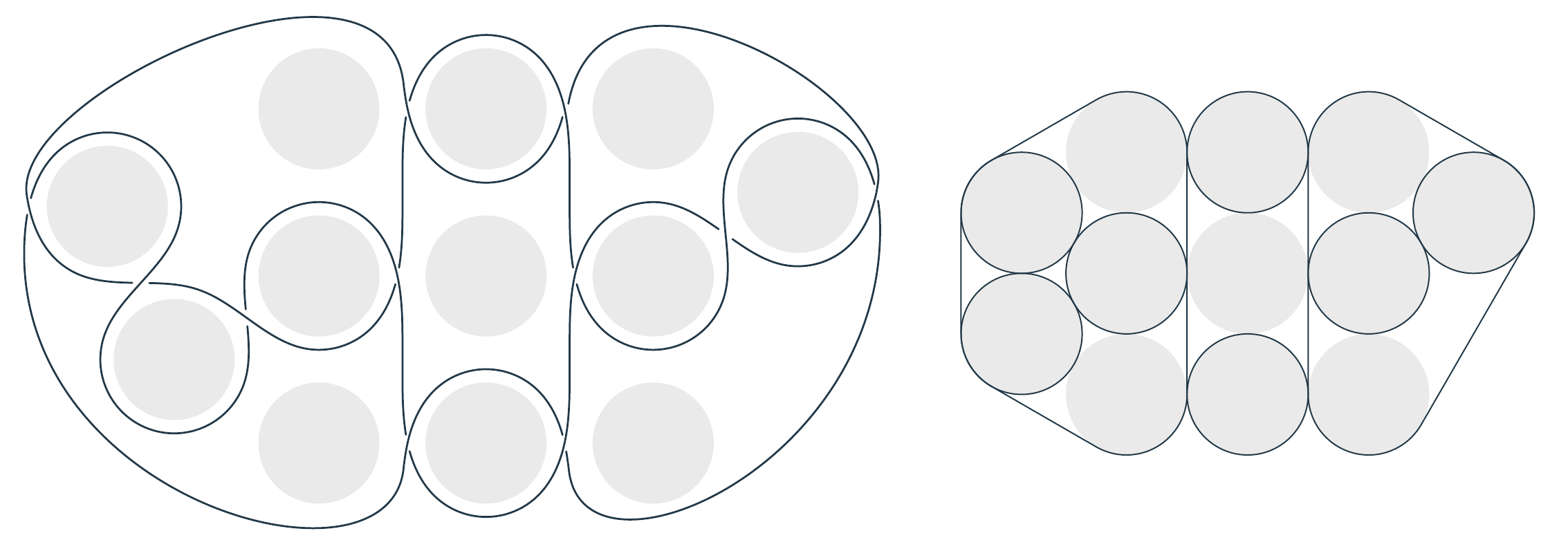}
\caption{A disk diagram with the crossings of the Goeritz diagram (top) and its limiting configuration (bottom). The shaded disks have radius one.}
\label{fig:goeritz-upper}
\end{figure}

\begin{lemma}
Let $[G]$ be the Goeritz unknot diagram. Then $\mathcal{E}([G])\leq18\pi+16+2\sqrt{3}$.
\end{lemma}

\begin{proof}
We can bring the disks and strands arbitrarily close to the lower configuration in Figure~\ref{fig:goeritz-upper} while keeping the crossings shown in the upper picture. In the limit we have seven unit circles and two outer curves. The straight segments of the left outer curve have lengths $4,2,2,2$, and those of the right outer curve have lengths $4,2,2\sqrt{3}$. On each outer curve the circular arcs have total length $2\pi$. Adding these lengths, we obtain
$$\mathcal{E}([G])\leq7(2\pi)+(2\pi+10)+(2\pi+6+2\sqrt{3})=18\pi+16+2\sqrt{3}.$$
\end{proof}

\begin{theorem}
The Goeritz unknot diagram is a Gordian unknot diagram with respect to disk diagram energy.
\end{theorem}

\begin{proof}
We check each diagram $[H]$ one Reidemeister move away from the Goeritz diagram $[G]$. For each edge $e$ of the shadow of $[H]$, we introduce a variable $x_e\geq 0$ for its length. If a simple cycle $C$ encloses $k$ bounded regions, then in any disk diagram with this shadow it encloses at least $k$ unit disks. By Definition--Lemma~\ref{lem:disc-cycle-length}, this gives the constraint
$$\sum_{e\in C}x_e\geq 2\pi+b(k).$$
Minimizing $\sum_e x_e$ under these constraints gives a lower bound for the disk diagram energy $\mathcal{E}([H])$.

As explained in Appendix~\ref{app:reidemeister-certification}, the only Reidemeister moves from $[G]$ are crossing-increasing moves of type I or type II. We computed the above lower bounds for a family of plane graphs containing the shadows of all diagrams obtained by such moves. Using exact rational arithmetic, we verified a lower bound of $20\pi+18\approxeq 80.832$ for type I moves and $18\pi+20\approxeq 76.549$ for type II moves. Both are larger than the upper bound $18\pi+16+2\sqrt{3}\approxeq 76.013$ for $\mathcal{E}([G])$. This shows that $[G]$ is a strict local minimizer of disk diagram energy. Thus $[G]$ and the trivial unknot diagram $[0]$ form a Gordian pair.
\end{proof}

\appendix
\section{Computation of the energy lower bounds}\label{app:reidemeister-certification}

We use the signed Gauss code of the Goeritz unknot diagram given in \cite[Figure~16]{BurtonChangLoefflerMariaDeMesmaySchleimerSedgwickSpreer2024}:
$$1,-2,3,-4,-5,6,-7,8,-9,-10,11, -1,2,-3,4,-11,10,7,-8,9,-6,5.$$
This Gauss code determines the Goeritz unknot diagram in $S^2$ up to reflection. We fix one of these realizations, since reflection preserves disk diagram energy. The complementary regions in $S^2$ are seven bigons, two quadrilaterals, two pentagons, and two hexagons. In particular, there are no monogons or triangles, so neither a crossing-decreasing type I move nor a type III move is possible. Further, along each of the two edges bounding any of the bigons, an overcrossing is followed by an undercrossing or vice versa. Thus no crossing-reducing type II move is possible either.

To enumerate the crossing-increasing Reidemeister moves, we insert two consecutive occurrences of a new crossing label $X$ into the Gauss code for a type I move. For a type II move, we insert two blocks of new crossing labels, $XY$ and either $XY$ or $YX$. These blocks may be inserted into the same gap of the Gauss code, corresponding to a move involving two subarcs of the same edge. We retain all realizations of the resulting Gauss codes in $S^2$ which agree with the cyclic orders at the original crossings and contain the monogon or bigon introduced by the corresponding Reidemeister move.

To get a shadow in $\R^2$, we need a choice of exterior face in the shadow in $S^2$. For simplicity, we consider all possible choices of the exterior face other than the newly introduced monogon or bigon, and do not identify equivalent plane shadows. This gives a family of $1888$ labeled plane shadows containing, up to reflection, the shadows of all neighbors of the Goeritz diagram. In particular, we check more cases than necessary.

We briefly explain how we verify the lower bounds obtained by linear programming. For each of the $1888$ labeled shadows in our list, we find nonnegative rational weights $y_C$ associated to simple cycles $C$, such that for every edge $e$ we have
$$\sum_{C\ni e}y_C\leq 1.$$
Let $D$ be a disk diagram with the corresponding shadow, and let $x_e$ denote the length of its edge $e$. By Definition--Lemma~\ref{lem:disc-cycle-length}, we have
$$\Len(D)=\sum_e x_e \geq \sum_C y_C\sum_{e\in C}x_e \geq \sum_C y_C\bigl(2\pi+b(k(C))\bigr),$$
where $k(C)$ is the number of bounded regions enclosed by $C$.

For each of the shadows in our list obtained by a type I move, we find weights giving a lower bound of at least $20\pi+18$, and for each of the shadows in our list obtained by a type II move, we find weights giving a lower bound of at least $18\pi+20$.

\noindent\textbf{Acknowledgements}
AI assistance (ChatGPT 6.3 Astra) was used to generate code for enumerating the Reidemeister neighbours of the Goeritz knot diagram and calculating the resulting lower bounds, to create Figure~\ref{fig:goeritz-upper}, and for proofreading the manuscript. All mathematical arguments and examples were developed solely by the authors.

\end{document}